\documentclass[11pt,a4paper]{amsart}
\usepackage[margin=25mm]{geometry}
\usepackage[numbers]{natbib}
\usepackage{hyperref}

\usepackage{amssymb,amsmath}
\usepackage{amsthm}
\usepackage{bbm, bm}
\usepackage{stmaryrd}
\usepackage{color}
\usepackage{graphicx}
\usepackage{caption}
\usepackage{float}
\usepackage{wrapfig}

\usepackage{lineno}

\usepackage{abstract}
\usepackage{orcidlink}
\usepackage{amsaddr}

\usepackage{epigraph}
\input xy
\xyoption{all} 

\numberwithin{equation}{section}

\newtheorem{theorem}{Theorem}[section]
\newtheorem{corollary}{Corollary}[section]
\newtheorem{lemma}{Lemma}[section]
\newtheorem{proposition}{Proposition}[section]

\theoremstyle{definition}
\newtheorem{definition}{Definition}[section]
\newtheorem{example}{Example}[section]

\newenvironment{remark}[1][Remark.]{\begin{trivlist}
\item[\hskip \labelsep {\bfseries #1}]  }{ \end{trivlist}}

\newcommand{\Dleft}{[\hspace{-1.5pt}[}
\newcommand{\Dright}{]\hspace{-1.5pt}]}
\newcommand{\SN}[1]{\Dleft #1 \Dright}

\newcommand{\rmd}{\textnormal{d}}

\DeclareMathOperator{\Vect}{Vect}

\DeclareMathOperator{\rank}{rank}

\DeclareMathOperator{\supp}{supp}

\font\black=cmbx10 \font\sblack=cmbx7 \font\ssblack=cmbx5 \font\blackital=cmmib10  \skewchar\blackital='177
\font\sblackital=cmmib7 \skewchar\sblackital='177 \font\ssblackital=cmmib5 \skewchar\ssblackital='177
\font\sanss=cmss10 \font\ssanss=cmss8 
\font\sssanss=cmss8 scaled 600 \font\blackboard=msbm10 \font\sblackboard=msbm7 \font\ssblackboard=msbm5
\font\caligr=eusm10 \font\scaligr=eusm7 \font\sscaligr=eusm5  \font\fraktur=eufm10
\font\sfraktur=eufm7 \font\ssfraktur=eufm5 
\font\bsymb=cmsy10 scaled\magstep2
\def\all#1{\setbox0=\hbox{\lower1.5pt\hbox{\bsymb
       \char"38}}\setbox1=\hbox{$_{#1}$} \box0\lower2pt\box1\;}
\def\exi#1{\setbox0=\hbox{\lower1.5pt\hbox{\bsymb \char"39}}
       \setbox1=\hbox{$_{#1}$} \box0\lower2pt\box1\;}

\def\tx#1{{\fam0\relax#1}}

\newfam\bifam
\textfont\bifam=\blackital \scriptfont\bifam=\sblackital \scriptscriptfont\bifam=\ssblackital

\newfam\blfam
\textfont\blfam=\black \scriptfont\blfam=\sblack \scriptscriptfont\blfam=\ssblack

\newfam\bbfam
\textfont\bbfam=\blackboard \scriptfont\bbfam=\sblackboard \scriptscriptfont\bbfam=\ssblackboard

\newfam\ssfam
\textfont\ssfam=\sanss \scriptfont\ssfam=\ssanss \scriptscriptfont\ssfam=\sssanss
\def\sss#1{{\fam\ssfam\relax#1}}

\newfam\clfam
\textfont\clfam=\caligr \scriptfont\clfam=\scaligr \scriptscriptfont\clfam=\sscaligr

\newfam\frfam
\textfont\frfam=\fraktur \scriptfont\frfam=\sfraktur \scriptscriptfont\frfam=\ssfraktur

\def\hpb#1{\setbox0=\hbox{${#1}$}
    \copy0 \kern-\wd0 \kern.2pt \box0}
\def\vpb#1{\setbox0=\hbox{${#1}$}
    \copy0 \kern-\wd0 \raise.08pt \box0}

\def\pmb#1{\setbox0\hbox{${#1}$} \copy0 \kern-\wd0 \kern.2pt \box0}
\def\pmbb#1{\setbox0\hbox{${#1}$} \copy0 \kern-\wd0
      \kern.2pt \copy0 \kern-\wd0 \kern.2pt \box0}
\def\pmbbb#1{\setbox0\hbox{${#1}$} \copy0 \kern-\wd0
      \kern.2pt \copy0 \kern-\wd0 \kern.2pt
    \copy0 \kern-\wd0 \kern.2pt \box0}
\def\pmxb#1{\setbox0\hbox{${#1}$} \copy0 \kern-\wd0
      \kern.2pt \copy0 \kern-\wd0 \kern.2pt
      \copy0 \kern-\wd0 \kern.2pt \copy0 \kern-\wd0 \kern.2pt \box0}
\def\pmxbb#1{\setbox0\hbox{${#1}$} \copy0 \kern-\wd0 \kern.2pt
      \copy0 \kern-\wd0 \kern.2pt
      \copy0 \kern-\wd0 \kern.2pt \copy0 \kern-\wd0 \kern.2pt
      \copy0 \kern-\wd0 \kern.2pt \box0}

\mathchardef\za="710B  
\mathchardef\zb="710C  
\mathchardef\zg="710D  
\mathchardef\zd="710E  
\mathchardef\zve="710F 
\mathchardef\zz="7110  
\mathchardef\zh="7111  
\mathchardef\zvy="7112 
\mathchardef\zi="7113  
\mathchardef\zk="7114  
\mathchardef\zl="7115  
\mathchardef\zm="7116  
\mathchardef\zn="7117  
\mathchardef\zx="7118  
\mathchardef\zp="7119  
\mathchardef\zr="711A  
\mathchardef\zs="711B  
\mathchardef\zt="711C  
\mathchardef\zu="711D  
\mathchardef\zvf="711E 
\mathchardef\zq="711F  
\mathchardef\zc="7120  
\mathchardef\zw="7121  
\mathchardef\ze="7122  
\mathchardef\zy="7123  
\mathchardef\zf="7124  
\mathchardef\zvr="7125 
\mathchardef\zvs="7126 
\mathchardef\zf="7127  
\mathchardef\zG="7000  
\mathchardef\zD="7001  
\mathchardef\zY="7002  
\mathchardef\zL="7003  
\mathchardef\zX="7004  
\mathchardef\zP="7005  
\mathchardef\zS="7006  
\mathchardef\zU="7007  
\mathchardef\zF="7008  
\mathchardef\zW="700A  
\mathchardef\zC="7009  

\newcommand{\be}{\begin{equation}}
\newcommand{\ee}{\end{equation}}

\newcommand{\bea}{\begin{eqnarray}}
\newcommand{\eea}{\end{eqnarray}}
\def\*{{\textstyle *}}
\newcommand{\R}{{\mathbb R}}

\newcommand{\s}{{\textstyle *}}

\def\Sec{\sss{Sec}}
\def\Vect{\sss{Vect}}

\def\sT{{\sss T}}

\def\xi{\tx{i}}

\def\s*{{\scriptstyle *}}

\newcommand{\beas}{\begin{eqnarray*}}
\newcommand{\eeas}{\end{eqnarray*}}

\def\half{\frac{1}{2}}

\title{Are Geometric Transposed Poisson Algebras Interesting?} 
\author{Andrew James Bruce \,\orcidlink{0000-0001-8197-2263}
 }  
\address{Cardiff, United Kingdom}
   \email{andrewjamesbruce@googlemail.com}

   \date{\today}
 
\begin{document}
 \maketitle
\vspace{-20pt}
\begin{abstract}{  
\noindent A transposed Poisson algebra is a Poisson-like algebra in which the roles of the bracket and the associative product have been interchanged. It is a standard result that derivations generate transposed Poisson algebras on a unital associative algebra.  Thus, the only examples of transposed Poisson algebras on smooth functions on infinitely differentiable manifolds are described by a distinguished vector field. We reprove this result without employing the unit function---relying only on the local geometry---and extend this result to transposed Poisson algebras on the non-unital algebra of smooth compactly supported functions on a non-compact manifold, and to sections of line bundles.  Thus, transposed Poisson algebras are not new concepts within differential geometry. The results in this note in no way diminish the general theory of transposed Poisson algebras. }\\

\noindent {\Small \textbf{Keywords:} Transposed Poisson Algebras;~Jacobi Manifolds;~Poisson Geometry:~Lie Algebroids}  
\end{abstract}
%
%
\section{Introduction}
Poisson algebras and manifolds are found throughout mathematics and physics, such as deformation quantisation, integrable systems, Lie theory, geometric representation theory and geometric mechanics. Inspired by Bai, Bai, Guo, and Wu \cite{Bai:2023}\footnote{Bai et al. was posted on the arXiv in 2020 and is the initial source of transposed Poisson structures; at the time of writing, over sixty published articles have appeared on the subject.}, we consider transposed Poisson structures on the algebra of smooth functions on a manifold; we will refer to such smooth manifolds as \emph{transposed Poisson manifolds}. Loosely, a transposed Poisson algebra is a ``Poisson algebra'' in which the roles of the Lie bracket and multiplication have been swapped in the Leibniz rule. In this sense, transposed Poisson algebras are dual to Poisson algebras.  Commutators in the Novikov product of a Novikov--Poisson algebra are prototypical transposed Poisson algebras and led Bai et al. to propose the general definition. There is, at the time of writing, an active industry devoted to constructing transposed Poisson algebras and uncovering their classification; for example, we have \cite{Beites:2023,Kaygorodov:2025,Kaygorodov:2025b,Yang:2024,Yang:2026,Zeng:2024}. The notion can be extended to a transposed Poisson superalgebra, see \cite{Abramov:2024} for details.  We will not consider transposed Poisson supermanifolds here, but the core results of this note generalise to that setting; in particular, note that smooth partitions of unity exist in the category of real supermanifolds. For a review and list of open questions, the reader may consult \cite{Beites:2024}.\par  
We show that the Lie bracket on a transposed Poisson manifold is local; we do not make any initial assumption about this in the definition. The local property forces the Lie bracket to be of a particular kind; the bracket is determined by a vector field $E$  on the manifold. In general, we know that any local Lie bracket---often referred to as a \emph{Jacobi bracket}---is defined by a bivector field and vector field on the manifold $(\Lambda , E)$, subject to a compatibility condition. If the vector field vanishes, we have a Poisson manifold. Transposed Poisson manifolds are dual to Poisson manifolds in that they are Jacobi manifolds with vanishing bivector fields. Informally, we can think of general Jacobi manifolds as a mixture of Poisson and transposed Poisson manifolds.\par 
The result presented here is a special case of a more general result. In particular, \cite[Theorem 6]{Beites:2024} states that if the underlying associative algebra of a transposed Poisson algebra is unital, but not necessarily commutative, then the Lie bracket is defined via a derivation of the algebra. Our proof is independent of this more general statement. The schematic of our proof is the following:\par 
\medskip 

\noindent \setlength{\fboxsep}{5pt}\fbox{
Half-derivation~$\Longrightarrow$~Locality of Bracket~$\Longrightarrow$~Jacobi Structure~$\Longrightarrow$~Half-derivation~$\Longrightarrow$~$\Lambda =0$}  
\smallskip 

Thus, our proof establishes the \emph{geometric mechanism} of the `collapse' of transposed Poisson structures on smooth manifolds to just a vector field.  Importantly, the proof does not rely on the unit function.  This allows us to generalise the result to transposed Poisson structures on compactly supported functions on a non-compact manifold.  Note, in this case, we do not have the unit function and so cannot apply the direct algebraic proof for unital associative algebras. Finally, we examine the situation of a transposed Kirillov bundle, i.e., we consider a natural generalisation of a transposed Poisson algebra on the sections of a line bundle.  We show that locally, the situation is the same as transposed Poisson algebras on smooth functions. 
\begin{remark}
In a complementary direction, La Rosa \cite{LaRosa:2026} studies transposed Poisson structures on graded manifolds and F-algebroids using Gerstenhaber and Lie--Rinehart algebras. Our approach is purely classical, relying only on the local geometry.  
\end{remark}

%
%
\subsection*{Conventions} All our manifolds $M$ will be real, finite-dimensional, Hausdorff and second-countable. We will work in the $C^\infty$ category. We will assume basic knowledge of Poisson and Jacobi geometry, including familiarity with Lie algebroids. All relevant facts will be recalled in this note.  For Jacobi geometry, the reader may consult Grabowski \cite{Grabowski:2013} and Vaisman \cite{Vaisman:2002}; for a modern perspective, see Bruce, Grabowska, \& Grabowski \cite{Bruce:2017}. For lectures on Poisson geometry, we refer the reader to Crainic, Fernandes, \& Mărcuț \cite{Crainic:2021}. Our standard reference for Lie algebroids is Mackenzie \cite{Mackenzie:2005}.
%
%
\subsection*{Transposed Poisson Algebras}
The idea with transposed Poisson algebras is to switch the role of the Lie bracket and multiplication that define a Poisson algebra. The original notion is due to Bai et al. \cite{Bai:2023}. For further results and references, the reader may consult Beites,  Ferreira, \& Kaygorodov \cite{Beites:2024}.
\begin{definition}\label{def:TransPoissAlg} A \emph{transposed Poisson algebra} is a triple $\big (\mathfrak{g}, \cdot, [-,-] \big)$ where
\begin{enumerate}
\item $\mathfrak{g}$ is a vector space (over a field $\mathbb{K}$),
\item $(\mathfrak{g}, \cdot)$ is an associative  algebra,
\item  $(\mathfrak{g}, [-,-])$ is a Lie algebra 
\end{enumerate}
subject to the compatibility condition
\begin{equation}\label{eqn:MixLeib}
2 z\cdot [x,y] = [z\cdot x,y]+[x,z\cdot y]\,, \qquad \forall\, x,y,z \in \mathfrak{g}\,.
\end{equation}
\end{definition}
The above equation \eqref{eqn:MixLeib} tells us that multiplication of the Lie bracket by an element of $\mathfrak{g}$ is a $\half$-derivation. The factor of $2$ is essential in the general theory. We remark that the more general notion of a $\delta$-derivation is due to Filippov \cite{Filippov:1998}.
\begin{remark}
Transposed Poisson algebras share some features with Poisson algebras and have a rich structure with several interesting identities. The reader should consult Bai et al. \cite{Bai:2023}.
\end{remark}  
\begin{example}\label{exm:VecField}
Let $M$ be a manifold and $E\in \Vect(M)$ be a chosen vector field. Then the algebra of functions $C^\infty(M)$ is a transposed Poisson algebra where the Lie bracket is
$$[f,g] := f E(g) -  E(f)g\,,$$
for all $f,g \in C^\infty(M)$. Moreover, we have the Lie algebroid $A = M \times \R$, where we identify $\Sec(A) \cong C^\infty(M)$, and the anchor map is given by $\rho_f := f E$.
\end{example}
Example \ref{exm:VecField} is exhaustive due to the following.
 \begin{theorem}[Theorem 6 of \cite{Beites:2024}] 
 Let $(A, \cdot, [-,-])$ be a (complex or real) transposed Poisson algebra. If $(A, \cdot)$ is a unital associative (not necessarily commutative) algebra, then there exists a derivation $D$ of $(A, \cdot)$ such that 
 $$[x,y] = x D(y)- D(x)y\,.$$
  \end{theorem}
 The proof of this theorem relies on the existence of the unit element, and one can deduce that $D(x)= [1, x]$.  Without the unit element, in general, not all transposed Poisson algebras `collapse' to derivations. 
 %
 
 %
%
\section{Geometric Transposed Poisson Structures}
\subsection{Transposed Poisson Manifolds} \label{subsec:TranPoisMan}
 The definition of a transposed Poisson manifold is the natural one following the standard definition of a Poisson manifold.
\begin{definition}\label{def:TransPoissMan}
A \emph{transposed Poisson manifold} is a pair $(M,\{-,- \})$, where $M$ is a manifold and $\{-,-\}$ is a Lie bracket on $C^\infty(M)$, subject to the $\half$-derivation (or transposed Leibniz) rule 
$$2 h\{f,g\} = \{hf, g\} +\{f, hg\}\,,$$
for all $f,g$ and $h\in C^\infty(M)$.
\end{definition}
In other words, a transposed Poisson manifold is a manifold such that $(C^\infty(M), \cdot, \{-,-\})$ is a transposed Poisson algebra (see Definition \ref{def:TransPoissAlg}). Note that we have not assumed that the Lie bracket is local. We will show that the $\half$-derivation rule forces the Lie bracket to be local, i.e., the values of $\{f,g\}$ on an open subset $U \subset M$ depend only on the values of $f$ and $g$ on $U$.
\begin{lemma}\label{lem:fgComCon}
Let $(M,\{-,- \})$ be a transposed Poisson manifold. Then 
\begin{equation*}  
  2 h_1 h_2 \, \{ f ,  g\} = \{h_1 f , h_2 g\} +  \{h_2 f , h_1 g\} \,,
\end{equation*}
for all $h_1, h_2,f$, and $g  \in C^\infty(M)$.
\end{lemma}
\begin{proof}
Repeated application of the $\half$-derivation rule establishes the lemma. In particular, we directly have the pair
\begin{align*}
2 h_1 \, \{ h_2 f, g  \} = \{h_1h_2 f, g \} + \{ h_2 f, h_1 g \}\,, && 2 h_1 \, \{f, h_2 g \} = \{ h_1 f, h_2 g \} + \{ f, h_1 h_2 g\}\,.
\end{align*}
Adding these two together, on the LHS we have $2 h_1 \, \{ h_2 f, g  \}  + 2  h_1 \, \{f, h_2 g \} = 4 h_1 h_2\, \{ f,g\}$. Then we have 
\begin{align*}
4 h_1 h_2\, \{ f,g\} & =   \{ h_1 f, h_2 g \}+ \{ h_2 f, h_1 g \} +  \{h_1h_2 f, g \} + \{ f, h_1 h_2 g\} \\
& = \{ h_1 f, h_2 g \}+ \{ h_2 f, h_1 g \} + 2 h_1 h_2 \, \{f,g \}\,.
\end{align*}
Thus, $2 h_1 h_2 \, \{ f ,  g\} = \{h_1 f , h_2 g\} +  \{h_2 f , h_1 g\}$ as required. 
\end{proof}
\begin{remark}
See \cite[Theorem 2.5]{Bai:2023} for a proof of the above lemma and other interesting identities.
\end{remark}
\begin{proposition}\label{prop:vVanish}
Let $(M,\{-,- \})$ be a transposed Poisson manifold, and let $g\in C^\infty(M)$ be a function that vanishes on a neighbourhood $U \subset M$ of a point $m \in M$. Then $\{f,g\}(m)=0$ for all $f \in C^\infty(M)$.
\end{proposition}
\begin{proof}
Given the data of the proposition, pick a bump function $\varphi$ such that $\supp(\varphi) \subset U$ and $\varphi(m)=1$. Thus, $ \varphi g$ vanishes identically as the function is zero on $U$ and $\varphi =0$ outside of $U$.  Lemma \ref{lem:fgComCon}, by setting $h_1= h_2 = \varphi$, allows us to write
$$\{\varphi f, \varphi g \} + \{\varphi f , \varphi g \} = 2 \varphi^2 \{f,g\}\,.$$ 
As we have a Lie bracket and  $ \varphi g$ vanishes, we observe that $\varphi^2\{f,g\}=0$. Thus, evaluating this at the point $m$, we establish the proposition, i.e., 
$$\varphi^2(m)\{f,g\}(m) = \{f,g\}(m) = 0\,.$$
\end{proof}
\begin{corollary}\label{coro:LocalBracket}
Let $(M,\{-,- \})$ be a transposed Poisson manifold, and let $f,g\in C^\infty(M)$ be arbitrary. The values of $\{f,g\}$ on an open subset $U \subset M$ depend only on the values of $f$ and $g$ on $U$.
\end{corollary}
\begin{remark}
Up to this point, the skew-symmetry of the bracket and the Jacobi identity have not been used. However, these properties are essential in the following discussion.
\end{remark}
Corollary \ref{coro:LocalBracket} can be rephrased as stating that the Lie bracket of a transposed Poisson manifold is local. Thus, transposed Poisson manifolds are, by definition, \emph{Jacobi manifolds}, i.e., manifolds with local Lie brackets.  We know that any local Lie bracket---commonly referred to as a \emph{Jacobi bracket}---on $C^\infty(M)$ must be of the form (see, for example, \cite{Grabowski:1992,Grabowski:2003,Guedira:1984,Kirillov:1976,Lichnerowicz:1978})
\begin{subequations}
\begin{equation}
\{f,g\}_{\Lambda,E} = \Lambda(\rmd f, \rmd g) + f E(g) - E(f)g\,,
\end{equation}
where $\Lambda$ is a bivector field and $E$ a vector field on $M$. That is, the Lie bracket is determined by first-order differential operators.  The Jacobi identity forces 
\begin{align}\label{eqn:JacCon}
\SN{\Lambda, \Lambda} = 2 E \wedge \Lambda\,,  \qquad \textnormal{and} \qquad \SN{\Lambda, E} =0\,,
\end{align}
\end{subequations}
where $\SN{-,-}$ is the Schouten-Nijenhuis bracket of multivector fields. 
\begin{theorem}\label{trm:TransPoissJaco}
Let $(M, \{-,-\})$ be a transposed Poisson manifold. Then the Lie bracket is necessarily a Jacobi bracket with $\Lambda =0$.
\end{theorem}
\begin{proof}
The arguments preceding the theorem establish that we have a Jacobi bracket. A quick calculation shows
\begin{align}\label{eqn:GenLeibRul}
\{hf,g\}_{\Lambda,E} + \{f,hg\}_{\Lambda,E} &=  2h\big ( \Lambda(\rmd f, \rmd g) + f E(g)- E(f)g \big)+ g\Lambda(\rmd f , \rmd h) + f \Lambda(\rmd h, \rmd g)\,,
\end{align}
for all $f,h$, and $g  \in C^\infty(M)$.
\begin{enumerate}
 \item If $\Lambda =0$, the bracket reduces to $\{f,g\} = fE(g)-E(f)g$ and equation \eqref{eqn:GenLeibRul} is precisely the $\half$-derivation rule.
\item Assuming that we have  the $\half$-derivation rule, the last two terms of the RHS of  \eqref{eqn:GenLeibRul} vanish. As $f,g$ and $h$ are arbitrary, it must be the case that $\Lambda =0$.
\end{enumerate}
\end{proof}
Note that the compatibility condition \eqref{eqn:JacCon} is trivially satisfied when $\Lambda=0$. That is, there are no conditions on the vector field $E$. Clearly, $\{1, f\} = E(f)$ as expected. Moreover, in  \eqref{eqn:GenLeibRul}, we may set $f=1$ and deduce that $\Lambda(\rmd g , \rmd h)=0$ for arbitrary $g,h$. Thus, $\Lambda =0$. However, we wish to avoid using the unit function so that the proof may generalise to non-unital cases.
\begin{corollary}
Every transposed Poisson algebra on $C^\infty(M)$ is equivalent to a  Lie algebroid $A= M \times \R$ where we identify $\Sec(A)\cong C^\infty(M)$, and the Lie bracket and anchor are defined as $[f,g] := \{ f,g\} =fE(g)-E(f)g$, and $\rho_f :=  f E$, respectively. 
\end{corollary}
%
%
\subsection{Transposed Poisson Structures on Compactly Supported Functions}\label{subsec:ComSuppTransPois}
We can attempt to circumvent the general `collapse' of transposed Poisson brackets on smooth manifolds by starting with such a structure defined on compactly supported functions on a non-compact manifold. As the algebra of compactly supported functions on a non-compact manifold is non-unital, we appear to have a loophole. However, the $\half$-derivation rule forces the Lie bracket to be local and so the loophole does not exist. More formally, we have the following.
\begin{theorem}
Let $M$ be a non-compact manifold and suppose that the (non-unital) algebra of compactly supported functions $C^\infty_c(M)$ is equipped with a transposed Poisson structure (see Definition \ref{def:TransPoissAlg}).  Then the Lie bracket is a Jacobi bracket with $\Lambda =0$.
\end{theorem}
\begin{proof}
The proof of Proposition \ref{prop:vVanish} remains fully valid because the local bump function
is, by definition, compactly supported and can be chosen appropriately. Thus, the Lie bracket is local. By Kirillov's characterisation adapted to local operators on test functions, the Lie bracket must be a Jacobi bracket and so described by a bivector field and a vector field $(\Lambda, E)$.\par 
To establish $\Lambda =0$, consider $f, g, h \in C^\infty_c(M)$ such that at a chosen point $m \in M$, $f(m)=1$ and $g(m)=0$. Furthermore, we will assume that $\rmd f(m)$ and $\rmd g(m)$ are non-zero covectors (such compactly supported functions can always be found). With these compactly supported functions, the $\half$-derivation rule (see the proof of Theorem \ref{trm:TransPoissJaco} and equation \eqref{eqn:GenLeibRul}) implies that $ g(m) \Lambda(\rmd f, \rmd h )(m) + f(m) \Lambda(\rmd h, \rmd g)(m)=\Lambda(\rmd h, \rmd g)(m) =0$. Note that  $g, h \in C^\infty_c(M)$ can be chosen so that $\rmd g(m)$ and $\rmd h(m)$ span any desired pair of covectors in $\sT_{m}^*M$, which implies that the skew-symmetric bilinear form $\Lambda _{m}$ must vanish identically at $m$. As the point $m$ is arbitrary, we conclude that $\Lambda = 0$ globally. 
\end{proof}
As the transposed Poisson structure is a Jacobi structure completely specified by a vector field $E$, we immediately have the following.  
\begin{corollary}
The transposed Poisson structure on $C^\infty_c(M)$ uniquely extends to a transposed Poisson structure on $C^\infty(M)$, i.e., $M$ is a transposed Poisson manifold, and so defines a  Lie algebroid $A= M \times \R$ where we identify $\Sec(A)\cong C^\infty(M)$. The Lie bracket and anchor are defined as $[f,g] := \{ f,g\} =fE(g)-E(f)g$, and $\rho_f :=  f  E$, respectively.
\end{corollary}
%
%
\subsection{Transposed Kirillov Bundles}\label{subsec:TranKiri}
The final situation we will consider is replacing functions on a smooth manifold with sections of a line bundle. We make the following definition.
\begin{definition}
A \emph{transposed Kirillov bundle} is a line bundle $\pi : L \rightarrow M$ equipped with a Lie bracket on its sections that satisfies the $\half$-derivation rule
$$2 f \, [\psi, \phi] = [f \psi, \phi] + [\psi, f \phi]\,,$$
for all $f \in C^\infty(M)$ and $\psi, \phi \in \Sec(L)$.
\end{definition}
We do not suppose the Lie bracket is local. However, via minor changes to the arguments presented in  Section \ref{subsec:TranPoisMan}, we see that the $\half$-derivation rule forces the Lie bracket to be a local Lie bracket. More formally, we have the following.
\begin{lemma}
Let $(L, [-,-])$ be a transposed Kirillov bundle and let $\psi,  \phi \in \Sec(L)$. Then the values of $[\psi, \phi]$ on an open subset  $U \subset M$ depend only on the values of $\psi$ and $\phi$ on $U$. 
\end{lemma} 
\begin{proof}
Repeated application of the $\half$-derivation rule on sections yields the module analogue of Lemma \ref{lem:fgComCon}, namely $2 h_1 h_2 [\psi, \phi] = [h_1 \psi, h_2 \phi] + [h_2 \psi, h_1 \phi]$ for all $h_1, h_2 \in C^\infty(M)$ and $\psi, \phi \in \Sec(L)$. Assuming $\phi$ vanishes on a neighbourhood $U \subset M$ of $m \in M$,  and choosing a bump function $\varphi \in C^\infty(M)$ with $\supp(\varphi) \subset U$ and $\varphi(m)=1$, gives $\varphi \phi = 0$. Thus, setting $h_1 = h_2 = \varphi$ yields $2\varphi^2 [\psi, \phi] = 2[\varphi \psi, \varphi \phi] = 0$, and evaluating at $m$ gives $[\psi, \phi](m) = 0$.
\end{proof}
Let us take an open $U \subset M$ that trivialises the line bundle, i.e., $\pi^{-1}\big(U\big) \stackrel{\sim}{\rightarrow} U \times \R$. By picking a local basis of sections, we write $\psi|_U = f  e$ and $\phi|_U  = g  e$, with $f,g \in C^\infty(U)$. Using the fact that the Lie bracket is local, we know via Kirillov that 
\begin{equation}
[\psi, \phi]|_U = \big(\Lambda(\rmd f, \rmd g) + f E(g)- E(f)g  \big)\,e\,,
\end{equation}
with $\Lambda \in \mathfrak{X}^2(U)$ and $E \in \Vect(U)$. That is, locally we have a Jacobi bracket. As before, the $\half$-derivation rule forces, in any trivialisation, $\Lambda =0$. Thus we have the following.
\begin{theorem}
Any transposed Kirillov bundle $(L, [-,-])$ is a Kirillov bundle such that, with respect to any local trivialisation $\pi^{-1} \big( U\big)\cong U \times \R$, the local bivector field $\Lambda \in \mathfrak{X}^2(U)$ vanishes. 
\end{theorem}
%
%
\section{Concluding Remarks}\label{sec:ConRem}
Starting from a transposed Poisson algebra on the space of smooth functions on a manifold or the space of smooth compactly supported functions on a non-compact manifold, we have shown that the Lie bracket is local. The $\half$-derivation rule forces the Jacobi structure to have a vanishing bivector field. Thus, there is nothing new in transposed Poisson manifolds or their local generalisation, which we referred to as transposed Kirillov bundles. We, of course, stress that this in no way diminishes the theory of transposed Poisson algebras; we only state that we cannot have new examples of transposed Poisson structures on smooth manifolds.\par 
The ``no-go mechanism'' via the $ \half$-derivation rule relies on smooth partitions of unity to force locality. Without bump functions, non-unital subalgebras of holomorphic functions on complex manifolds evade the local collapse. On general locally ringed spaces, the unit section still forces a collapse to a global derivation---though such derivations need not be local.\par 
One may wonder if transposed Lie algebroids of rank greater than one have a more interesting theory.  The answer is ``no''.  Let us define a \emph{transposed Lie algebroid} as a Lie algebroid $\pi: A \rightarrow M$ such that the Lie bracket satisfies $2f\, [u,v] = [fu, v] + [u, fv]$ for all $u,v \in \Sec(A)$ and $f \in C^\infty(M)$.  As the rank-1 case is covered in Section~\ref{subsec:TranKiri}, we will assume $\rank(A) \geq 2$. As $A$ is a Lie algebroid, so $[u,fv] = \rho_u(f)\, v + f \, [u,v]$, the $\half$-derivation rule forces the anchor map $\rho : \Sec(A) \rightarrow \Vect(M)$ to vanish and we are left with a totally intransitive Lie algebroid, i.e., a bundle of Lie algebras.  The only loophole here---avoiding Grabowski's theorem \cite[Theorem~3]{Grabowski:2003} on the collapse to Lie algebroids---is to drop the standard Leibniz rule entirely and look beyond what Grabowski \cite{Grabowski:2003} terms \emph{Lie QD-algebroids} (where $[u,fv] - f[u,v]$ is proportional to the section $v$), which in rank greater than one are equivalent to standard Lie algebroids. This observation sits comfortably with the independent (graded) algebraic results of La Rosa \cite{LaRosa:2026}, though in the author's opinion, such non-QD structures---having lost a standard Leibniz rule---are not natural in the context of differential geometry.
 %
%
\section*{Acknowledgements} 
The author thanks Janusz Grabowski for comments on earlier drafts of this note.


\end{document}